\documentclass[11pt,a4paper]{amsart}
\usepackage[hmargin=25mm,vmargin=18mm]{geometry}
\usepackage{amsmath,amssymb,mathtools}
\usepackage{tikz,tikz-cd}
\usepackage[hidelinks]{hyperref}
\hypersetup{pdftitle={A short geometric proof of the BGG resolution},pdfauthor={Vladimir S. Zhgoon}}
\newcommand{\cL}{\mathcal L}
\newcommand{\cO}{\mathcal O}
\newcommand{\cK}{\mathcal K}
\newcommand{\cE}{\mathcal E}
\newcommand{\cW}{\mathcal W}
\newcommand{\cR}{\mathcal R}
\newcommand{\g}{\mathfrak g}
\newcommand{\nplus}{\mathfrak u}
\newcommand{\uminus}{\mathfrak u^-}
\newcommand{\bplus}{\mathfrak b}
\newcommand{\tlie}{\mathfrak t}
\newcommand{\PP}{\mathbb P}
\newcommand{\Aone}{\mathbb A}
\newcommand{\wt}[1]{\langle #1,\alpha^\vee\rangle}
\newcommand{\codim}{\operatorname{codim}}
\newcommand{\ev}{\operatorname{ev}}
\newcommand{\Lie}{\operatorname{Lie}}
\newcommand{\Ind}{\operatorname{Ind}}
\newcommand{\Sym}{\operatorname{Sym}}
\newcommand{\Dist}{\operatorname{Dist}}
\newcommand{\dd}{\mathrm d}
\newcommand{\R}{\mathrm R}
\newtheorem{lemma}{Lemma}
\newtheorem{applemma}{Lemma}

\newtheorem*{theorem}{Theorem}
\theoremstyle{remark}

\title[A geometric proof of the BGG resolution]{A Short Geometric Proof of the BGG Resolution}
\author{Vladimir S. Zhgoon}
\date{}
\begin{document}
\maketitle
\noindent
The Bernstein--Gelfand--Gelfand resolution \cite{BGG} has a geometric
realization, due to Kempf \cite{Kempf}, as the restricted dual of the
Grothendieck--Cousin complex of a line bundle on the flag variety,
with respect to its Bruhat stratification. The corresponding
identification of local cohomology modules can be approached by
rank-one arguments: Brylinski \cite[Lemmas~3--4 and Proposition~7]{Brylinski}
uses the surjectivity of the boundary maps and a comparison of
characters. In their treatment of loop groups, Pressley and Segal
\cite[Lemma~14.5.5 and Proposition~14.5.6]{PressleySegal}
identify principal parts by differentiation along a root curve and
extend the argument by induction, under suitable analytic hypotheses.
For the Kac--Moody setting see also Kumar \cite[Section~9.3]{Kumar}.

We give a short algebraic-geometric proof for semisimple groups.
The main step is to pass from the local cohomology of a Bruhat cell to
that of an adjacent cell, changing both the degree and the weight
according to the shifted action of a simple reflection.
For this we combine the localization sequence with the two exact
sequences used by Demazure in his proof of Bott's theorem
\cite{Demazure68,Demazure}. Interpreting their common term by means of
relative jets on the minimal parabolic projection yields a
$G$-equivariant differential operator between the two line bundles.
Locally on a fiber it is a divided derivative, but its construction
from the relative diagonal and the canonical relative connection is
intrinsic. Thus the comparison of the two local cohomology groups
is an isomorphism of $\g$-modules, independently of the choice of
a local trivialization used to verify exactness.

By iteration, the terms of the Cousin complex are identified with
the restricted duals of Verma modules by comparison with the open
cell. Its exactness follows from the same two sequences of Demazure,
and the components of the BGG differential are recovered from the
boundary maps and the Bruhat order, without recourse to the general
theorem on embeddings of Verma modules. For the reader's convenience,
the necessary facts about local cohomology are recalled in the Appendix.

\smallskip
\noindent\textbf{1. Notation.}
Let $G$ be a connected semisimple group over an algebraically closed
field $k$ of characteristic zero, assumed simply connected without loss
of generality. Let $B=TU$ and $B^-=TU^-$ be opposite
Borel subgroups, and call positive the roots of $B$. We put
\[
 X=G/B^-,\qquad C_w=B\dot wB^-/B^-,\qquad
 \cL_\nu=G\times^{B^-}k_\nu ,
\]
where $w\in W=N_G(T)/T$ and $k_\nu$ is the one-dimensional $B^-$-module
of weight $\nu\in X^*(T)$. Thus $\codim_X C_w=\ell(w)$ and $C_e$ is the open
cell. As usual, $w\cdot\nu=w(\nu+\rho)-\rho$, with $\rho$ the half-sum of
the positive roots. We write $\g=\Lie G$.

For a locally closed subset $C\subset X$ we write $H^i_C(X,-)$
for local cohomology (Appendix). For a homogeneous bundle these groups
carry the infinitesimal action of $\g$.

\begin{theorem}
Let $\Lambda$ be a dominant integral weight. There are isomorphisms of
$\g$-modules
\begin{equation}\label{main}
 H^{\ell(w)}_{C_w}(X,\cL_\Lambda)
 \simeq H^0(C_e,\cL_{w\cdot\Lambda})
 \simeq M(w\cdot\Lambda)^\vee ,
\end{equation}
where $M(\nu)$ is the Verma module of highest weight $\nu$, and
$\vee$ denotes restricted contragredient duality.
\end{theorem}

\noindent\textbf{2. The two exact sequences.}
Let $\alpha$ be a simple root, $s=s_\alpha$, $P^-=P_\alpha^-$ the
corresponding minimal parabolic subgroup containing $B^-$, and
$\pi:X\to Y=G/P^-$ the natural projection. Put
\[
 V_{\xi,\alpha}=\Ind_{B^-}^{P^-}k_\xi
      =H^0(P^-/B^-,\cL_\xi|_{P^-/B^-})
 \qquad(\wt{\xi}=n\geq0).
\]
Induction here is algebraic induction, with left translation on functions
$f$ satisfying $f(pb)=\xi(b)^{-1}f(p)$. Since $P^-/B^-\simeq\PP^1$ and
$\cL_\xi|_{P^-/B^-}\simeq\cO(n)$, the module $V_{\xi,\alpha}$ has the
weights $\xi,\xi-\alpha,\ldots,s\xi$, each with multiplicity one.
The negative simple root operator connects successive weight spaces,
and $P_u^-=R_u(P^-)$ acts trivially. Evaluation at $eB^-$ gives the following
exact sequences of $B^-$-modules, due to Demazure \cite{Demazure}.
\begin{align}
 0&\longrightarrow K_\xi\longrightarrow V_{\xi,\alpha}
      \longrightarrow k_\xi\longrightarrow0,\label{dem1}\\
 0&\longrightarrow k_{s\xi}\longrightarrow K_\xi
      \longrightarrow V_{\xi-\alpha,\alpha}\longrightarrow0
      \qquad (n\geq2).\label{dem2}
\end{align}
For $n=0$, $K_\xi=0$, and for $n=1$, $K_\xi=k_{s\xi}$.
In \eqref{dem2} the quotient has the intermediate weights, linked by
nonzero negative root operators; rescaling the weight basis identifies
it with $V_{\xi-\alpha,\alpha}$.

Let $\mu$ be a weight such that $m=\wt{\mu}\geq0$. Choose a weight
$\varpi$ with $\wt{\varpi}=1$. Set
\[
 L=\cL_\mu,\quad L'=\cL_{s\cdot\mu},\quad
 \cR=\cL_\varpi,\quad \xi=\mu+\varpi .
\]
For a $B^-$-module $V$ denote by $\widetilde V$ the associated bundle
on $X$. If $V$ extends to $P^-$, then
$\widetilde V=\pi^*(G\times^{P^-} V)$, since on $P^-/B^-$ the isomorphism
$[p,v]\mapsto(pB^-,pv)$ trivializes it. In particular,
$\widetilde V_{\xi,\alpha}=\pi^*\pi_*\cL_\xi$.

For a weight $\nu$ put $d=\wt{\nu}$. The character $\nu-d\varpi$
extends to $P^-$; denote its line bundle on $Y$ by $\cL^Y_{\nu-d\varpi}$.
Thus, using the projection formula for direct images,
\[
 \cL_\nu\simeq\pi^*\cL^Y_{\nu-d\varpi}\otimes\cR^d,\qquad
 R^j\pi_*\cL_\nu\simeq\cL^Y_{\nu-d\varpi}\otimes R^j\pi_*\cR^d .
\]
By cohomology and base change, $R^j\pi_*\cR^d$ is locally free with
fibers $H^j(\PP^1,\cO(d))$.

On tensoring \eqref{dem1} and \eqref{dem2} by $k_{-\varpi}$ and passing
to bundles, we obtain
\begin{align}
 0&\longrightarrow\cK\longrightarrow\cW_+
       \xrightarrow{\ev}L\longrightarrow0,\label{seq1}\\
 0&\longrightarrow L'\longrightarrow\cK
       \longrightarrow\cW_-\longrightarrow0,\label{seq2}
\end{align}
where
\[
 \begin{split}
 \cK&=\widetilde K_\xi\otimes\cR^{-1},\\
 \cW_+&=\pi^*\pi_*\cL_\xi\otimes\cR^{-1},\\
 \cW_-&=\pi^*\pi_*\cL_{\xi-\alpha}\otimes\cR^{-1}.
 \end{split}
\]
Here $\cW_-=0$ if $m=0$, and $s\xi-\varpi=s\cdot\mu$.
Since $\cR^{-1}$ has fiber degree $-1$, the projection formula
\[
 \R\pi_*(\pi^*\mathcal F\otimes\cR^{-1})
 \simeq\mathcal F\otimes\R\pi_*\cR^{-1}=0
\]
for a locally free $\mathcal F$ on $Y$ gives $\R\pi_*\cW_\pm=0$.

\smallskip
\noindent\textbf{3. Relative jets.}
Let $F=X\times_Y X$, with projections $p_1,p_2$ onto $X$, and let
$\mathcal I$ be the ideal of the relative diagonal $\Delta$ in $F$.
Put $\omega_\pi=\Omega^1_{X/Y}$; thus
$\mathcal I/\mathcal I^2=\omega_\pi$ on $\Delta$, with
$p_2^*a-p_1^*a$ corresponding to $\dd a$.
Since $\pi$ is smooth of relative dimension one, $\Delta$ is a
Cartier divisor and
\[
 \mathcal I^r/\mathcal I^{r+1}\simeq\omega_\pi^{\otimes r}.
\]
Define the bundle of relative $r$-jets (principal parts, \cite[16.7]{EGA}) by
\[
 J^r_\pi L=p_{1*}\bigl(p_2^*L\otimes\cO_F/\mathcal I^{r+1}\bigr).
\]
The natural truncations give exact sequences
\begin{equation}\label{jets_general}
 0\longrightarrow L\otimes\omega_\pi^{\otimes r}
 \longrightarrow J^r_\pi L
 \longrightarrow J^{r-1}_\pi L\longrightarrow0
 \qquad(r\geq1).
\end{equation}
Here restriction to the infinitesimal neighborhoods of $\Delta$ is
finite over $X$, so that taking the direct image introduces no
higher terms. Set $J^{-1}_\pi L=0$ and $J^0_\pi L=L$.

We first interpret the common term of Demazure's sequences using
$\mathcal I$. Flat base change identifies the evaluation kernel
in \eqref{seq1} and the subline in \eqref{seq2} as follows.
\[
 \begin{split}
 \cK&=p_{1*}(\mathcal I\otimes p_2^*(L\otimes\cR))
                                     \otimes\cR^{-1},\\
 L'&=p_{1*}(\mathcal I^{m+1}\otimes p_2^*(L\otimes\cR))
                                     \otimes\cR^{-1}\ \subset\ \cK .
 \end{split}
\]
Indeed, on a fiber the first space consists of sections of
$\cO(m+1)$ vanishing at the marked point, and the second consists
of those vanishing to order $m+1$. The last space is precisely
the extreme weight line of \eqref{dem2}.

Put $E=\pi_*L$, $\cE=\pi^*E$, and let
$\mathcal M=\ker(\pi^*\pi_*\cR\to\cR)$. Evaluation at the second point
identifies
\[
 p_1^*\mathcal M\simeq\mathcal I\otimes p_2^*\cR
\]
since a nonzero section of $\cO(1)$ vanishing at the first point
has a simple zero there. Restricting to $\Delta$ gives
$\mathcal M\simeq\cR\otimes\omega_\pi$. Taking the first direct
image and using the projection formula now gives
\begin{equation}\label{kernel}
 \cK\simeq\cE\otimes\omega_\pi .
\end{equation}

Write $\theta_r:\cE\to J^r_\pi L$ for the map assigning to a fiber
section its $r$-jet. In particular,
\begin{equation}\label{theta}
 \theta_m:\cE\xrightarrow{\sim}J^m_\pi L,
\end{equation}
as $R^ip_{1*}(\mathcal I^{m+1}\otimes p_2^*L)=0$ for all $i$:
this bundle has degree $-1$ on each fiber of $p_1$.
Under \eqref{kernel}, the subline $L'\subset\cK$ is identified
with $p_{1*}(\mathcal I^m\otimes p_2^*L)\otimes\omega_\pi$.
Under $\theta_m$ this is the highest term of the $m$-jet, tensored
by $\omega_\pi$. Thus \eqref{seq2} becomes
\begin{equation}\label{jetseq}
 0\longrightarrow L\otimes\omega_\pi^{\otimes(m+1)}
 \xrightarrow{\iota}J^m_\pi L\otimes\omega_\pi
 \longrightarrow J^{m-1}_\pi L\otimes\omega_\pi
 \longrightarrow0 .
\end{equation}
Since $\omega_\pi=\cL_{-\alpha}$, the first term is $L'$.

The pullback $\cE=\pi^*E$ has a canonical relative connection
$\nabla_\pi:\cE\to\cE\otimes\omega_\pi=\cK$. We claim that
the image of $\nabla_\pi\theta_m^{-1}j^m_\pi$ is contained in
the subline $\iota(L')$ of $\cK$.

Indeed, for a local section $f$ of $L$, let $P$ denote the evaluation
on $F$ of $\theta_m^{-1}j^m_\pi f$. By the definition of the $m$-jet,
$p_2^*f-P\in\mathcal I^{m+1}\otimes p_2^*L$. Differentiation
with respect to the first point, keeping the second point fixed, gives
\[
 d_{p_2}(\mathcal I^{m+1})\subset
      \mathcal I^m\otimes p_1^*\omega_\pi .
\]
Since $d_{p_2}(p_2^*f)=0$, it follows that
\[
 d_{p_2}P\in\mathcal I^m\otimes p_2^*L\otimes p_1^*\omega_\pi.
\]
Under \eqref{kernel}, $\nabla_\pi\theta_m^{-1}j^m_\pi f$
therefore belongs to
$p_{1*}(\mathcal I^m\otimes p_2^*L)\otimes\omega_\pi=\iota(L')$.
We define
\begin{equation}\label{operator}
 D_{\alpha,\mu}=\frac{1}{m+1}\,
       \iota^{-1}\nabla_\pi\theta_m^{-1}j^m_\pi:L\to L',
\end{equation}
where $\iota^{-1}$ is taken on the image of $\iota$.
All the bundles and maps in this construction are naturally
$G$-equivariant, since $L$ is $G$-linearized, the relative
diagonal is $G$-invariant, and the relative connection is canonical.

In a projective coordinate $z$ with the usual frame of $\cO(m)$, the
section with the prescribed $m$-jet at $z$ is the polynomial
\[
 P_z(u)=\sum_{j=0}^m\frac{f^{(j)}(z)}{j!}(u-z)^j.
\]
Differentiating with respect to $z$ with $u$ fixed gives
\[
 \frac{\partial P_z(u)}{\partial z}
   =\frac{f^{(m+1)}(z)}{m!}(u-z)^m .
\]
With the conormal convention above, $\iota$ identifies the coefficient
of $(u-z)^m$, tensored by $\dd z$, with the target frame of
$L'=L\otimes\omega_\pi^{\otimes(m+1)}$. Thus
\begin{equation}\label{coordinate}
 D_{\alpha,\mu}f=\frac{1}{(m+1)!}
                         \frac{\partial^{m+1}f}{\partial z^{m+1}}.
\end{equation}

\smallskip
\noindent\textbf{4. The main step.}
Let $w\in W$ be such that $\ell(ws)=\ell(w)+1$. The decomposition
of $P^-/B^-$ into two cells gives
\[
 D=\pi(C_w)=\pi(C_{ws}),\quad S=\pi^{-1}D,\quad
 Z=C_{ws},\quad S^\circ=S\setminus Z=C_w.
\]
The restriction to $Z$ is an isomorphism onto $D$, and the
restriction to $S^\circ$ is an affine-line bundle over $D$.

\begin{center}
\begin{tikzpicture}[x=1cm,y=1cm, every node/.style={font=\small}]
 \foreach \x in {0,1.3,2.6,3.9} {
   \draw (\x,1.2) ellipse (.27 and .73);
   \fill (\x,1.93) circle (1.5pt);
   \draw[densely dotted] (\x,.47)--(\x,-.55);
 }
 \draw (0,1.93)--(3.9,1.93);
 \draw[thick] (0,-.55)--(3.9,-.55);
 \node[right] at (4.25,1.93) {$Z=C_{ws}$ (section)};
 \node[right] at (4.25,1.15) {$S^\circ=C_w$ (affine-line fibers)};
 \node[right] at (4.25,-.55) {$D\subset Y$};
 \draw[->] (1.95,.38)--(1.95,-.41);
 \node[right] at (1.98,-.015) {$\pi$};
 \node[above] at (1.95,2.02) {$S=\pi^{-1}D$};
 \pgfresetboundingbox
 \path[use as bounding box] (-.27,-.82) rectangle (4.17,2.44);
\end{tikzpicture}
\end{center}

\begin{lemma}\label{shiftlem}
If $c=\ell(w)$ and $\wt{\mu}\geq-1$, there is an isomorphism of
$\g$-modules
\begin{equation}\label{shift}
 H^{c+1}_{C_{ws}}(X,\cL_\mu)
       \simeq H^c_{C_w}(X,\cL_{s\cdot\mu}).
\end{equation}
\end{lemma}

\begin{proof}
We first suppose that $m=\wt{\mu}\geq0$.
By Lemma~\ref{excisionlem} we may remove the boundary of $D$ and its
inverse image, making $D$, $S$ and $Z$ closed.
Since $R^j\pi_*L=0$ for $j>0$, Lemma~\ref{supportlem} gives
$H^i_S(X,L)=H^i_D(Y,E)$. By Lemma~\ref{vanishlem}, the cohomology
with support in $S$, $S^\circ$ and $Z$ is concentrated in degrees
$c$, $c$ and $c+1$, respectively.
Similarly, $\R\pi_*L'$ is concentrated in degree $1$, with
$R^1\pi_*L'$ locally free, so
\[
 H^c_S(X,L')\simeq H^{c-1}_D(Y,R^1\pi_*L')=0.
\]
By naturality, $D_{\alpha,\mu}r=0$, where
$r:H^c_S(X,L)\to H^c_{S^\circ}(X,L)$ is restriction.

Hence the localization sequence (Lemma~\ref{localizationlem}) for
$Z\subset S$ determines a unique map $\Phi$ making the following
diagram commute:
\begin{equation}\label{diagram}
\begin{tikzcd}[column sep=1.6em,row sep=2.1em]
 0\arrow[r]&H^c_D(Y,E)\arrow[r,"r"]&H^c_{S^\circ}(X,L)
 \arrow[r,"\partial_\alpha"]\arrow[dr,"D_{\alpha,\mu}"'] &
 H^{c+1}_Z(X,L)\arrow[r]\arrow[d,"\Phi"]&0\\
 &&&H^c_{S^\circ}(X,L')&
\end{tikzcd}
\end{equation}
Both $\partial_\alpha$ and $D_{\alpha,\mu}$ are
$\g$-linear, by naturality and by \eqref{operator}, respectively;
hence so is $\Phi$.

To prove that $\Phi$ is an isomorphism, let $P$ be opposite to $P^-$
with respect to $T$, and $P_u=R_u(P)$. The big cell
$V=\dot wP_uP^-/P^-$ is parametrized uniquely by $P_u$
($U=P_u\rtimes U_\alpha$ and $U_\alpha\subset P^-$).
Ordering the root subgroups of $\dot w^{-1}U\dot w$ with those in
$P_u$ first and those in $P^-$ last gives
\[
 D=\dot w(P_u\cap\dot w^{-1}U\dot w)P^-/P^-\subset V.
\]
The section of the principal $P^-$-bundle $G\to Y$ over $V$,
$\dot wp_uP^-\mapsto\dot wp_u$, takes values on $D$ in $U\dot w$.
Since $w\alpha>0$, it gives a trivialization adapted to both cells:
\[
 \pi^{-1}V=V\times\PP^1,\quad
 S^\circ=D\times\Aone^1,\quad Z=D\times\{\infty\}.
\]
Let $q:V\times\Aone^1\to V$ be the affine projection, and
write $q_*L$ and $q_*L'$ for the direct images of the restrictions
of the line bundles to $V\times\Aone^1$. As $S^\circ=q^{-1}D$,
excision and Lemma~\ref{supportlem} give, for $\mathcal F=L,L'$,
\[
 H^i_{S^\circ}(X,\mathcal F)\simeq H^i_D(V,q_*\mathcal F),
\]
since $R^j q_*\mathcal F=0$ for $j>0$. Under these identifications and
$H^i_D(Y,E)\simeq H^i_D(V,E|_V)$, restriction is induced by
$E|_V\to q_*L$. The operator $D_{\alpha,\mu}$ is relative, so
$q_*D_{\alpha,\mu}$ is $\cO_V$-linear.

The trivialization of the bundles identifies the sequence
\[
 0\longrightarrow E|_V\longrightarrow q_*L
 \xrightarrow{q_*D_{\alpha,\mu}} q_*L'\longrightarrow0
\]
with $\cO_V$ tensored over $k$ with
\[
 0\longrightarrow k[z]_{\leq m}\longrightarrow k[z]
 \xrightarrow{\partial_z^{m+1}/(m+1)!}k[z]\longrightarrow0.
\]
It is exact by \eqref{coordinate}. Applying cohomology with support
in $D$ and using the concentration in degree $c$ established above,
we get
\[
 0\longrightarrow H^c_D(Y,E)\xrightarrow{r}H^c_{S^\circ}(X,L)
 \xrightarrow{D_{\alpha,\mu}}H^c_{S^\circ}(X,L')\longrightarrow0.
\]
By \eqref{diagram}, $\Phi$ is an isomorphism. The choice of section
was used only to establish exactness.

Finally, if $m=-1$, then $s\cdot\mu=\mu$ and $\R\pi_*L=0$
by Section~2.
The boundary map itself is an isomorphism, and its inverse gives
\eqref{shift}.
\end{proof}

\noindent\textbf{5. Reduction to the open cell.}
Let $\Lambda$ be dominant and write $w=s_1\cdots s_r$ as a reduced
product of simple reflections. Put
\[
 w_i=s_1\cdots s_i,\qquad v_i=s_{i+1}\cdots s_r,\qquad
 \mu_i=v_i\cdot\Lambda\quad(0\leq i\leq r).
\]
Then $\mu_r=\Lambda$, $\mu_0=w\cdot\Lambda$, and
$\mu_{i-1}=s_i\cdot\mu_i$. If $\alpha_i$ is the simple root
corresponding to $s_i$, the reducedness of the product implies
$v_i^{-1}\alpha_i>0$. Thus
\[
 \langle\mu_i,\alpha_i^\vee\rangle
  =\langle\Lambda+\rho,(v_i^{-1}\alpha_i)^\vee\rangle-1\geq0 .
\]
Lemma~\ref{shiftlem} applies at every step and gives
\[
 H^i_{C_{w_i}}(X,\cL_{\mu_i})
       \simeq H^{i-1}_{C_{w_{i-1}}}(X,\cL_{\mu_{i-1}}).
\]
Iteration proves the first isomorphism of \eqref{main}. Only one
reduced expression is needed for this assertion.

\smallskip
\noindent\textbf{6. The Verma module.}
Let $A_\nu=H^0(C_e,\cL_\nu)$ for any integral weight $\nu$.
The identification $C_e\simeq U$ trivializes $\cL_\nu$ by
$uB^-\mapsto u$. Hence $A_\nu\simeq k[U]$ as a vector space, with
the fiber character $\nu$ understood. Let $\tau$ be the Chevalley
anti-involution of $U(\g)$ which fixes $\tlie=\Lie T$ and exchanges
the positive and negative simple root vectors. Define
\[
 A_\nu^\vee=\bigoplus_\gamma(A_\nu)_\gamma^*,
 \qquad (a\varphi)(f)=\varphi(\tau(a)f).
\]
Evaluation at $o=eB^-$, followed by a fixed nonzero functional on
the fiber, gives a functional $\delta_o$ of weight $\nu$ in
$A_\nu^\vee$. Since $U^-$ fixes $o$ and acts trivially on the fiber,
the positive root operators annihilate $\delta_o$. There is therefore
a homomorphism
\begin{equation}\label{verma}
 M(\nu)=U(\g)\otimes_{U(\bplus)}k_\nu
      \longrightarrow A_\nu^\vee,\qquad
 a v_\nu\longmapsto (f\mapsto\delta_o(\tau(a)f)),
\end{equation}
where $\bplus=\Lie B$.

Root subgroup coordinates on $U$ have weights $-\beta$, $\beta>0$.
It follows that weight spaces are finite-dimensional and every
functional with finite weight support annihilates some power of the
maximal ideal $\mathfrak m_o$ of $o$. Conversely, the dual of each
finite jet space is contained in the restricted dual. Thus, with
the fiber character understood,
\[
 A_\nu^\vee=\Dist_o(U)
           =\bigcup_{d\geq0}(k[U]/\mathfrak m_o^{d+1})^* .
\]
Filter this space by order of distributions and $M(\nu)$ by degree
in $U(\uminus)$. By the Poincar\'e--Birkhoff--Witt theorem, the map
induced by \eqref{verma} on their graded pieces is
\[
 \Sym^d\uminus\xrightarrow{\tau}\Sym^d\nplus
 \xrightarrow{\sim}(\mathfrak m_o^d/\mathfrak m_o^{d+1})^*.
\]
The last map is the perfect pairing given by the principal symbols
of invariant derivatives at the identity, in characteristic zero.
Thus \eqref{verma} is an isomorphism. Restricted contragredient
duality is involutive here, and this proves the second isomorphism
of \eqref{main}.

\smallskip
\noindent\textbf{7. The resolution.}
Since $\R\pi_*\cW_\pm=0$ (Section~2), Lemma~\ref{supportlem} gives
$H^i_S(X,\cW_\pm)=0$ for all $i$ and every $S=\pi^{-1}D$ with $D$
locally closed in $Y$.
The connecting map of \eqref{seq1} and the inclusion in \eqref{seq2} yield
\begin{equation}\label{bott}
 H^i_S(X,L)\xrightarrow{\sim}H^{i+1}_S(X,\cK)
       \xleftarrow{\sim}H^{i+1}_S(X,L').
\end{equation}
For $S=X$ this is Demazure's argument for the vanishing theorem.
Use a reduced expression of the longest element $w_0$, of length
$N=\dim X$, and the inequalities of Section~5. We obtain
\[
 H^i(X,\cL_\Lambda)
      \simeq H^{i+N}(X,\cL_{w_0\cdot\Lambda})=0\qquad(i>0).
\]
On the other hand, the filtration by the closed sets
$Z_p=\bigcup_{\ell(w)\geq p} C_w$ gives, by Lemma~\ref{filtrationlem},
the spectral sequence
\[
 E_1^{p,q}=\bigoplus_{\ell(w)=p}H^{p+q}_{C_w}(X,\cL_\Lambda)
       \Longrightarrow H^{p+q}(X,\cL_\Lambda).
\]
By Lemma~\ref{vanishlem}, local cohomology is concentrated in the
codimension of each cell. Hence only the row $q=0$ survives on the first page, and the
Cousin complex is a coresolution of $H^0(X,\cL_\Lambda)$. Its
differential consists of the localization boundary maps. Taking the
restricted dual, which is exact on the weight spaces, and using
\eqref{main}, we obtain
\begin{equation}\label{bgg}
 0\longrightarrow F_N\longrightarrow\cdots\longrightarrow F_1
 \longrightarrow M(\Lambda)\longrightarrow V(\Lambda)
 \longrightarrow0,\qquad
 F_p=\bigoplus_{\ell(w)=p}M(w\cdot\Lambda).
\end{equation}
Indeed, the last module $H^0(X,\cL_\Lambda)^\vee$ is finite-dimensional
by projectivity. It is generated by its highest vector of weight
$\Lambda$, which survives since the weights of $F_1$ are strictly
below $\Lambda$. By complete reducibility this module is the irreducible
module $V(\Lambda)$.

It remains to identify the components of the differential in
\eqref{bgg}. Write $d_{w,v}$ for the component from the summand
indexed by $w$ to that indexed by $v$. It can be nonzero only if
$v\lessdot w$ in the Bruhat order. For $w=vs_\alpha$ the component
is dual to the surjective boundary map of \eqref{diagram}, by
excision. It is consequently an embedding.

For an arbitrary cover $v\lessdot w$, choose a right descent $s$ of
$w$. If $v\ne ws$, the lifting property of the Bruhat order gives
$vs<v$ and $vs\lessdot ws$. The interval $[vs,w]$ has exactly
two intermediate elements, $v$ and $ws$. Indeed, if $x\ne ws$
is an intermediate element, the lifting property gives $xs<x$,
and applying the same property to $vs<x$ gives $v\leq x$,
whence $x=v$. The identity $d^2=0$ gives
\[
 d_{v,vs}d_{w,v}=-d_{ws,vs}d_{w,ws}.
\]
By induction on $\ell(w)$, both arrows on the right are injective,
the second being the simple-reflection case. Thus $d_{w,v}$ is
injective as well.

The same argument shows that compositions along saturated chains
from $w$ to $e$ agree up to sign. By induction the part of a chain below
$v\ne ws$ can be replaced by one through $vs$. The preceding identity
then replaces $v$ by $ws$, and induction below $ws$ completes the
argument. Choosing one such composition to embed each
$M(w\cdot\Lambda)$ in $M(\Lambda)$ gives the usual signs of the
BGG differential. This proves \eqref{bgg} with its asserted maps.

\bigskip
\noindent\textbf{Appendix. Local cohomology.}
We recall the elementary facts used above (see \cite{LocalCoh}
and \cite[Appendix B]{Kumar}). For a closed subset $Z\subset X$ and
a sheaf $\mathcal F$ of abelian groups, put
\[
 \Gamma_Z(X,\mathcal F)=
 \ker\bigl(\Gamma(X,\mathcal F)\longrightarrow
                 \Gamma(X\setminus Z,\mathcal F)\bigr).
\]
The groups $H^i_Z(X,\mathcal F)$ are its right derived functors.
For locally closed $Z$, they are defined by the same construction
on $X\setminus(\overline Z\setminus Z)$, where $Z$ is closed.
In particular, $H^i_Z(X,\mathcal F)$ refers to cohomology with support,
not to cohomology with compact support.

\setcounter{equation}{0}
\renewcommand{\theequation}{A.\arabic{equation}}
\renewcommand{\theHequation}{appendix.\arabic{equation}}

\begin{applemma}[Excision]\label{excisionlem}
If $V\subset X$ is open and contains a locally closed subset $Z$,
restriction induces an isomorphism
\[
 H^i_Z(X,\mathcal F)\xrightarrow{\sim}H^i_Z(V,\mathcal F|_V).
\]
\end{applemma}
\noindent See \cite[Proposition~1.3]{LocalCoh}.

\begin{applemma}[Change of supports]\label{localizationlem}
Let $S\subset X$ be locally closed and let $Z$ be closed in $S$.
There is a natural long exact sequence
\begin{equation}\label{locseq}
 \cdots\to H^i_Z(X,\mathcal F)\to H^i_S(X,\mathcal F)
 \to H^i_{S\setminus Z}(X,\mathcal F)
 \xrightarrow{\partial}H^{i+1}_Z(X,\mathcal F)\to\cdots .
\end{equation}
\end{applemma}
\noindent See \cite[Proposition~1.9]{LocalCoh}.

\begin{applemma}\label{supportlem}
Let $f:X_0\to Y_0$ be a morphism of schemes, let $D$ be a locally
closed subset of $Y_0$ and put $S=f^{-1}D$. For any sheaf $\mathcal F$
of abelian groups on $X_0$ there is a natural isomorphism
\[
 \R\Gamma_S(X_0,\mathcal F)
 \simeq \R\Gamma_D(Y_0,\R f_*\mathcal F).
\]
In particular, there is a spectral sequence
\begin{equation}\label{supportss}
 E_2^{i,j}=H^i_D(Y_0,R^j f_*\mathcal F)
 \Longrightarrow H^{i+j}_S(X_0,\mathcal F).
\end{equation}
\end{applemma}

\begin{proof}
By Lemma~\ref{excisionlem} we may suppose that $D$ and $S$ are closed. For an
injective resolution $\mathcal F\to I_\bullet$, each $I_j$ is
flasque, and so is $f_*I_j$. The latter sheaves are therefore
$\Gamma_D(Y_0,-)$-acyclic: for a flasque sheaf, restriction to the
complement of $D$ is surjective, and both open sets have no higher
cohomology (\cite[III, Lemma 2.4 and Exercise 2.3(c)]{Hartshorne}).
The assertion follows from the termwise equality
\[
 \Gamma_S(X_0,I_j)=\Gamma_D(Y_0,f_*I_j)
\]
and the spectral sequence of a composite of left exact functors.
\end{proof}

\begin{applemma}\label{vanishlem}
Let $X_0$ be a smooth variety, $Z_0\subset X_0$ a smooth affine
locally closed subvariety of pure codimension $c$, and $\mathcal F$
a locally free coherent sheaf on $X_0$. Then
\[
 H^i_{Z_0}(X_0,\mathcal F)=0\qquad(i\ne c).
\]
\end{applemma}

\begin{proof}
By Lemma~\ref{excisionlem} suppose that $Z_0$ is closed, with ideal $\mathcal J$
locally generated by a regular sequence of length $c$. Hence
$\mathcal H^q_{Z_0}(\mathcal F)=0$ for $q\ne c$, and
\[
 \mathcal H^c_{Z_0}(\mathcal F)=\varinjlim_n
   \mathcal{E}xt^c_{X_0}(\mathcal O_{X_0}/\mathcal J^n,\mathcal F).
\]
Each term is coherent on an affine nilpotent thickening of $Z_0$,
hence acyclic, and so is the limit (cohomology commutes with
filtered direct limits). Thus only $E_2^{0,c}$ can be nonzero in
\[
 E_2^{p,q}=H^p(X_0,\mathcal H^q_{Z_0}(\mathcal F))
 \Longrightarrow H^{p+q}_{Z_0}(X_0,\mathcal F).\qedhere
\]
\end{proof}

\begin{applemma}[Filtrations]\label{filtrationlem}
Let $X=Z_0\supset Z_1\supset\cdots\supset Z_{N+1}=\varnothing$
be a finite filtration by closed subsets. Then
\begin{equation}\label{filtrationss}
 E_1^{p,q}=H^{p+q}_{Z_p\setminus Z_{p+1}}(X,\mathcal F)
 \Longrightarrow H^{p+q}(X,\mathcal F).
\end{equation}
The differential $d_1^{p,q}$ is the composite
\[
 H^{p+q}_{Z_p\setminus Z_{p+1}}(X,\mathcal F)
 \xrightarrow{\partial} H^{p+q+1}_{Z_{p+1}}(X,\mathcal F)
 \longrightarrow H^{p+q+1}_{Z_{p+1}\setminus Z_{p+2}}(X,\mathcal F).
\]
If the cohomology of each stratum is concentrated in degree $p$,
the row $q=0$ is the Grothendieck--Cousin complex.
\end{applemma}
\begin{proof}
The sequences \eqref{locseq} for $Z_{p+1}\subset Z_p$ form the exact
couple of the filtration, giving \eqref{filtrationss} and the stated
differential. Finiteness ensures convergence.
\end{proof}

\end{document}